\documentclass[11pt,reqno]{amsart}

\usepackage[utf8]{inputenc}
\usepackage[T1]{fontenc}
\usepackage{amsmath,amssymb,amsthm,mathtools}
\usepackage[margin=1in]{geometry}
\usepackage{enumitem}
\usepackage[colorlinks=true,linkcolor=blue,citecolor=blue]{hyperref}
\usepackage{xcolor}

\newtheorem{theorem}{Theorem}[section]

\newtheorem{lemma}[theorem]{Lemma}
\newtheorem{corollary}[theorem]{Corollary}
\theoremstyle{definition}
\newtheorem{definition}[theorem]{Definition}
\theoremstyle{remark}
\newtheorem{remark}[theorem]{Remark}

\numberwithin{equation}{section}

\newcommand{\R}{\mathbb{R}}

\newcommand{\eps}{\varepsilon}
\newcommand{\etainf}{\eta_{\infty,k}}

\begin{document}

\title[Clustered nodal solutions of the planar H\'enon problem]{Clustered nodal solutions of the planar H\'enon problem:\\ quasiradiality and optimal number of peaks}

\author{Francesca Gladiali}
\address{Dipartimento di Scienze Chimiche, Fisiche, Matematiche e Naturali, Universit\`a degli Studi di Sassari, Via Vienna 2, 07100 Sassari, Italy}
\email{fgladiali@uniss.it}

\author{Pingping Yang}
\address{Hubei Key Laboratory of Mathematical Sciences, Central China Normal University, Wuhan 430079, P.~R.~China}
\email{ypp15623175603@mails.ccnu.edu.cn}

\subjclass[2020]{35J60, 35B40, 35B06, 35J15}
\keywords{H\'enon problem; Lane-Emden problem; sign-changing solutions; nodal set; large exponent; Pohozaev identity}

\begin{abstract}
We consider the H\'enon problem $-\Delta u=|x|^\alpha|u|^{p-1}u$ in a bounded planar domain $\Omega$, that contains the origin, with Dirichlet boundary conditions, as $p\to+\infty$. In a recent paper we constructed, in $k$-symmetric domains, sign-changing solutions made of a positive H\'enon bubble at the origin surrounded by $k$ negative bubbles at the vertices of a regular $k$-polygon collapsing to $0$, for every integer $k$ with $\frac{3(2+\alpha)}2<k<\frac{2+\alpha}2\,\bar t$, $\bar t\approx5.1869$. Here we show that these solutions are quasiradial: they have exactly two nodal domains and their nodal line does not touch $\partial\Omega$. Moreover, using Green's representation formula and a Pohozaev identity, we prove that the range of $k$ is sharp, up to the endpoints, for any family of solutions with this clustered profile. 
\end{abstract}

\maketitle

\section{Introduction and main results}
In this paper we consider the H\'enon problem
\begin{equation}\label{eq:H}
\begin{cases}
-\Delta u=|x|^\alpha|u|^{p-1}u & \text{in }\Omega,\\
u=0 & \text{on }\partial\Omega,
\end{cases}
\end{equation}
where $\Omega\subset\mathbb R^2$ is a smooth bounded domain with $0\in\Omega$,
$\alpha\ge0$ is a parameter and $p>1$. This problem was introduced by H\'enon
in \cite{H} in the study of stellar clusters, and it has been widely studied
in recent years. When $\alpha=0$, \eqref{eq:H} is the Lane-Emden problem. In
the plane, problem \eqref{eq:H} admits solutions for every $p>1$, and the
interesting regime is $p\to+\infty$, where concentration phenomena occur, see
\cite{RW,AdG} for $\alpha=0$ and \cite{EPW} for $\alpha>0$.

Very recently, in \cite{GY}, and in \cite{BIP} for $\alpha=0$, sign-changing
solutions to \eqref{eq:H} which concentrate at the origin and form a cluster
were constructed. The expression \emph{cluster of bubbles} commonly refers to
a superposition of bubbles centred and concentrating at a finite number of
different points, when these points collapse towards each other with a speed
of collision slower than the speeds of concentration.

These clustered solutions are closely related to some nonradial nodal
solutions previously found in the unit disc $B\subset\mathbb R^2$, which we
now recall.
In \cite{AG,GS}, and in \cite{GI} for $\alpha=0$, the
least energy radial nodal solution has been studied. As $p\to+\infty$, it
concentrates at the origin as a tower of bubbles of alternating sign, see
\cite{GGP14} for $\alpha=0$ and \cite{AG}. However, there are nodal solutions
which bifurcate from the radial one and whose energy is below the energy of
the radial solution, see \cite{GI,AG}; this phenomenon is
related to the spherical harmonics $\cos(j\theta)$, for suitable values of $j$, which are invariant under the rotation of angle $2\pi/j$ and the reflection with respect to the $x_1$-axis.
Minimizing the energy among nodal functions invariant under the
group generated by the rotation of angle $2\pi/k$ and the reflection with
respect to the $x_1$-axis, one obtains nodal solutions to \eqref{eq:H} which
are not radial. This is possible for $k=3,4,5$ when $\alpha=0$, and for
$2\le k<k_0$ when $\alpha>0$, where
\[
k_0:=\frac{2+\alpha}{2}\,\bar t,\qquad
\bar t:=1+\frac{2\sqrt e}{\hat t}\approx5.1869,
\]
and $\hat t$ is the unique solution of $2\sqrt e\log\hat t+\hat t=0$.
Moreover, computing the energy carried by each nodal domain as $p\to+\infty$
and comparing it with the energy of the radial nodal solution, one can show
that, for some of these values of $k$, these least energy nodal solutions,
which are not radial, have exactly two nodal domains and their nodal line
does not intersect the boundary. Solutions of this type have been called
\emph{quasiradial}. This happens for $k=3,4,5$ when $\alpha=0$, see
\cite{GI}, and for
\[
k>\Big[\frac{2+\alpha}{2}\,\gamma-1\Big]
\]
when $\alpha>0$, see \cite{GS} and \cite{AG}, where $[\cdot]$ denotes the
integer part and $\gamma\approx4.859$ is the constant characterized in
\cite[Proposition 2.6]{GS}.

The natural question is then what these nodal solutions look like for $p$ large. The expected answer is that they look like a cluster of bubbles
concentrating at the origin, and this question motivated the existence results
in \cite{BIP}, for $\alpha=0$, and in \cite{GY}, for $\alpha>0$, which we
summarize here. Assume that $\Omega$ is symmetric with respect to the
$x_1$-axis and invariant under the rotation of angle $2\pi/k$, where
$k\in\mathbb N$ satisfies
\begin{equation}\label{eq:range}
\frac{3(2+\alpha)}{2}<k<k_0 .
\end{equation}
Since $k$ is an integer, \eqref{eq:range} is equivalent to condition (1.4) in
\cite{GY}, namely $\frac{3(2+\alpha)}{2}<k\le\lceil k_0\rceil-1$. Then, for
$p$ large, there exists a nodal $k$-symmetric solution $u_p$ such that
\[
u_p=\tau_p\big(PU_1-\eta_pPU_2\big)+o\Big(\frac1p\Big)
\quad\text{in }L^\infty_{\rm loc}(\Omega\setminus\{0\}),
\]
see \cite[Theorem 1.1]{GY}, where $P$ is the projection onto $H^1_0(\Omega)$,
$U_1$ is a H\'enon bubble at $0$ of scale $\delta_p$ and $U_2$ describes $k$
standard bubbles centred at the $k$ roots of $x^k=\rho_p^k$, of scale
$\beta_p$ in the variable $x^k$ (see (P1) below), and
\begin{equation}\label{eq:param}
\begin{gathered}
p\tau_p\to A_k,\qquad
\eta_p\to\eta_{\infty,k}:=\frac{2(2+\alpha)}{2k-2-\alpha},\\
\delta_p=e^{-(b_k+o(1))p},\qquad
\beta_p=e^{-(c_k+o(1))p},\qquad
\rho_p=e^{-(r_k+o(1))p},
\end{gathered}
\end{equation}
with explicit constants given in \eqref{eq:constants}; in particular
$\delta_p\ll\beta_p\ll\rho_p\to0$.
For $\alpha=0$, \eqref{eq:range} reads $k\in\{4,5\}$, and these solutions were
previously obtained in \cite{BIP}.

Two questions were left open in \cite{GY}. The first one
concerns the nodal set
\[
\mathcal N_p:=\{x\in\Omega:\ u_p(x)=0\}
\]
of the clustered solutions: it was not clear whether the clustered solutions
of \cite{GY} and \cite{BIP} are quasiradial for every $k$ in \eqref{eq:range},
or whether their nodal line may reach $\partial\Omega$ for small values of $k$.
Note that, for $\alpha>0$, \eqref{eq:range} can contain values of $k$ below
the threshold $\big[\frac{2+\alpha}{2}\gamma-1\big]$ of \cite{GS}.
The second
one concerns the range \eqref{eq:range} itself: the lower bound
$k>\frac{3(2+\alpha)}{2}$, which is equivalent to $\eta_{\infty,k}<1$, and the
upper bound $k<k_0$ arise in the construction of \cite{GY,BIP}, and it was not
known whether they are intrinsic to the clustered profile or a limitation of
the method. For $\alpha=0$, the latter question has been recently addressed in
\cite{WWWZ}, in the framework of a general bubble tree analysis of the
Lane--Emden problem, under symmetry assumptions on $\Omega$ and on the
solutions.

In this paper we answer both questions. Our first result shows that the
clustered solutions are quasiradial for every $k$ in \eqref{eq:range}.

\begin{theorem}\label{thm:nodal}
Let $\alpha\ge0$, let $k$ satisfy \eqref{eq:range}, let $\delta_p$ and $\rho_p$ as in \eqref{eq:param} and let $u_p$ be the solutions of 
\cite{GY} if $\alpha>0$, or of \cite{BIP} if $\alpha=0$. There exists $K>1$ such that, for $p$ large enough:
\begin{enumerate}[label=\textup{(\roman*)}]
\item $u_p>0$ in $\overline{B_{K\delta_p}(0)}$, $u_p<0$ in $\Omega\setminus B_{\rho_p/K}$, and $\partial_\nu u_p>0$ on $\partial\Omega$, with $\nu$ the outer normal;
\item $x\cdot\nabla u_p(x)<0$ for $K\delta_p\le|x|\le\rho_p/K$;
\item the nodal set of $u_p$, namely $\mathcal N_p:=\{x\in \Omega: u_p(x)=0\}$ is the smooth simple closed curve
\[
\mathcal N_p=\{x=r e^{i\theta}:\ r=g_p(\theta), \theta\in [0,2\pi)\},
\]
where $g_p\in C^\infty(\R)$ is even, $2\pi/k$-periodic, and $K\delta_p<g_p<\rho_p/K$. Uniformly in $\theta$,
\begin{align}\label{eq:gp}
\begin{aligned}
\log g_p(\theta)=-(a_k+o(1))p,
\qquad a_k=\frac{8k}{(2k+2+\alpha)^2}\log\frac{2k-2-\alpha}{2{(2+\alpha)}};
\end{aligned}
\end{align}
\item $u_p$ has exactly two nodal domains: 
\[\Omega^+:=
\{x\in \Omega : u_p(x)>0\}=\{0\}\cup\{x=re^{i\theta}:0<r<g_p(\theta)\},
\]
and 
\[\Omega^-:=\{x\in \Omega : u_p(x)<0\}=\Omega\setminus\overline{\Omega^+},\]
where $\Omega^+$ is star-shaped with respect to $0$, and $\Omega^-$ is connected and contains a neighborhood of $\partial\Omega$ in $\Omega$.
\end{enumerate}
In particular $u_p$ is quasiradial for $k$ satisfying \eqref{eq:range}, and the nodal line $\mathcal N_p$ shrinks to the origin as $p\to\infty$.
\end{theorem}

Since $r_k<a_k<b_k$ (see \eqref{eq:ab} below), the nodal line lies at a scale intermediate between that of the positive bubble and that of the polygon of negative peaks: $\delta_p\ll g_p\ll\rho_p$.
 
To state the second result we make precise what we mean by a clustered
family. Since our argument does not use the symmetries of the construction,
we give the definition without any symmetry assumption on $\Omega$ or on the
solutions, and without requiring the negative peaks to lie at the vertices of
a regular polygon; in this way the result applies to a slightly more general
class of solutions.
\begin{definition}\label{def:cluster}
Let $\alpha\ge 0$ and $k\ge 2$. Let $u_n$ be solutions to \eqref{eq:H} with
$p=p_n\to+\infty$ such that
\begin{equation}\label{eq:energy-bound}
p_n\int_\Omega |\nabla u_n|^2\,dx\le E_0
\end{equation}
and such that $0$ is the only concentration point, namely, setting
$V_n:=p_n|x|^\alpha|u_n|^{p_n-1}$, for every compact set
$K\subset\overline\Omega\setminus\{0\}$ there is $C_K>0$ with
$\sup_K V_n\le C_K$.
We say that $(u_n)$ is a \emph{$k$-cluster} (with one positive bubble at the
origin and $k$ negative bubbles) if there exist $\rho_n\to0$ and points
$\xi_{1,n},\dots,\xi_{k,n}\in\Omega$ with
\begin{equation}\label{eq:polygon}
c\,\rho_n\le|\xi_{j,n}|\le C\rho_n,\qquad
c\,\rho_n\le|\xi_{i,n}-\xi_{j,n}|\le C\rho_n\quad(i\neq j),
\end{equation}
for some constants $0<c\le C$, such that, setting
\[
\mu_n:=u_n(0),\qquad m_{j,n}:=-u_n(\xi_{j,n}),
\]
\[
\varepsilon_n^{-(2+\alpha)}:=p_n\mu_n^{p_n-1},\qquad
\sigma_{j,n}^{-2}:=p_n\, m_{j,n}^{p_n-1}|\xi_{j,n}|^{\alpha},
\]
the following hold:
\begin{itemize}
\item[(C1)] $\mu_n>0$, $m_{j,n}>0$ for every $j=1,\dots,k$, and
$m_{j,n}-m_{1,n}\to0$ for every $j$;
\item[(C2)] in $C^0_{\rm loc}(\mathbb R^2)$
\[
\frac{p_n}{\mu_n}\big(u_n(\varepsilon_n y)-\mu_n\big)\to U^+,\qquad
\frac{p_n}{m_{j,n}}\big(-u_n(\xi_{j,n}+\sigma_{j,n} y)-m_{j,n}\big)\to U^-_j ,
\]
where $-\Delta U^+=|y|^\alpha e^{U^+}$ and $-\Delta U^-_j=e^{U^-_j}$ in
$\mathbb R^2$, with $\int_{\mathbb R^2}|y|^\alpha e^{U^+}<\infty$ and
$\int_{\mathbb R^2}e^{U^-_j}<\infty$;
\item[(C3)] $\dfrac{\rho_n}{\varepsilon_n+\max_j\sigma_{j,n}}\to+\infty$;
\item[(C4)] $\displaystyle\lim_{r\to0}\lim_{n\to\infty}
\int_{B_r(0)}V_n\,dx=4\pi(2+\alpha)+8\pi k$.
\end{itemize}
\end{definition}
Condition (C3) is the bubble cluster condition of \cite[Definition 3.6]{WWWZ}.
For any sequence $p_n\to+\infty$, the solutions $u_{p_n}$ of \cite{GY} (and
of \cite{BIP} for $\alpha=0$) are $k$-clusters, with $\rho_n=\rho_{p_n}$ and
$\xi_{j,n}=\rho_{p_n}e^{2\pi i(j-1)/k}$: \eqref{eq:energy-bound} follows from
\cite[(1.9)]{GY} and (C4) from \cite[Lemmas 4.2 and 5.2]{GY}; (C1) follows
from the symmetry of $u_p$; (C2) from \eqref{eq:near0}--\eqref{eq:nearpeak};
(C3) from (P2). Finally, (P1) and \eqref{eq:middle} give $|u_p|\le C/p$ on
compact subsets of $\overline\Omega\setminus\{0\}$, so $0$ is the only
concentration point.\\
Our second result, based on Green's representation formula and a Pohozaev
identity, shows that the range \eqref{eq:range} is sharp, up to the endpoints, for
every $k$-cluster.
\begin{theorem}\label{thm:necessary}
Let $\alpha\ge0$, $k\ge2$, and let $(u_n)$ be a $k$-cluster. Then
$\frac{3(2+\alpha)}{2}\le k\le k_0=\frac{2+\alpha}{2}\bar t$, and
\[
\mu_n\to A_k,\qquad m_{j,n}\to\eta_{\infty,k}A_k\ \ (j=1,\dots,k),\qquad
\frac1{p_n}\log\frac1{\rho_n}\to r_k,
\]
with $\eta_{\infty,k}=\frac{2(2+\alpha)}{2k-2-\alpha}$ and $r_k,A_k$ as in \eqref{eq:constants}.
In particular, if $k=\frac{3(2+\alpha)}{2}$, then
$\frac1{p_n}\log\frac1{\rho_n}\to0$ and $\mu_n,m_{j,n}\to\sqrt e$.
\end{theorem}
\begin{remark}\label{rem:WWWZ}
For $\alpha=0$, Theorem~\ref{thm:necessary} recovers
\cite[Theorem 1.11]{WWWZ}, where it is shown, for domains and solutions
invariant under the rotation of angle $2\pi/k$, that a cluster made of one
positive bubble at the origin and $k$ negative bubbles at the vertices of a
regular $k$-polygon, collapsing to $0$ as in (C3) and carrying all the mass,
can exist only for $k\in\{3,4,5\}$; the limits of the heights and of the
rates coincide with ours, see \cite[Lemma 5.11]{WWWZ}.
Theorem~\ref{thm:necessary} extends this result in two directions: it holds
for every $\alpha\ge0$, and it requires neither the symmetry of $\Omega$ and
$u_n$ nor the regularity of the polygon, but only \eqref{eq:polygon} and a
common limit for the heights of the negative peaks.
\end{remark}
Combining Theorem \ref{thm:necessary} with \cite[Theorem 1.1]{GY} and \cite{BIP} we obtain:
\begin{corollary}\label{cor:sharp}
Let $\alpha\ge0$. A $k$-cluster exists, in every domain satisfying the symmetry
assumptions of \cite{GY}, for every integer $k$ with
$\frac{3(2+\alpha)}{2}<k<\frac{2+\alpha}{2}\bar t$, and does not exist, in any
domain, for $k<\frac{3(2+\alpha)}{2}$ or $k>\frac{2+\alpha}{2}\bar t$. Thus the
range \eqref{eq:range} is optimal, up to the endpoints.
\end{corollary}

\begin{remark}\label{rem:mech}
The lower bound has a simple explanation. The Pohozaev identity on a small
ball containing the whole cluster forces the ratio between the heights of the
negative and of the positive peaks to be $\eta_{\infty,k}$. Comparing, through
Green's formula, the values of $u_n$ at the origin and at a negative peak gives
\[
\log\eta_{\infty,k}=-\ell\,\frac{(1+\eta_{\infty,k})(2k\eta_{\infty,k}-2-\alpha)}{\eta_{\infty,k}},
\qquad \ell=\lim_n\frac1{p_n}\log\frac1{\rho_n}\ge0 .
\]
Since $2k\eta_{\infty,k}>2+\alpha$, the cluster can collapse to the origin only
if the negative peaks are not higher than the positive one, i.e.
$\eta_{\infty,k}\le1$.
For $\alpha=0$, Theorem \ref{thm:necessary} gives $k\in\{3,4,5\}$; the clusters of \cite{BIP} with $k=4,5$ therefore exhaust the possible cases, except possibly the borderline $k=3$. The endpoint cases $k=\frac{3(2+\alpha)}2$ and $k=k_0$ (when they are integers) remain open: there the exponential rates degenerate and the construction of \cite{GY} does not apply.
\end{remark}

\begin{remark}
Theorem~\ref{thm:necessary} also shows that the values of the parameters
found in \cite{GY} are not a by-product of the ansatz: the limits $A_k$ and
$\eta_{\infty,k}A_k$ of the heights and the rate $r_k$ are the same for every
$k$-cluster. On the other hand, Definition~\ref{def:cluster} requires
$\rho_n\to0$: families in which the negative peaks do not collapse to the
origin concentrate at $k+1$ distinct points and are not covered by our
result; solutions of this type are constructed in \cite{ZY} in the unit disc.
\end{remark}

The paper is organized as follows. In Section \ref{sec:prelim} we collect the facts from \cite{GY} that we need. Theorem \ref{thm:nodal} is proved in Section \ref{sec:nodal}, Theorem \ref{thm:necessary} in Section \ref{sec:sharp}.

\section{Preliminaries}\label{sec:prelim}

First we recall that the constants in \eqref{eq:param} are, see \cite[(1.8)]{GY},
\begin{equation}\label{eq:constants}
\begin{gathered}
A_k=\sqrt e\ \etainf^{-\frac{8k(2+\alpha)}{(2k+2+\alpha)^2}},\qquad
b_k=\frac1{2(2+\alpha)}\Big(1+\frac{16k(2+\alpha)}{(2k+2+\alpha)^2}\log\frac1{\etainf}\Big),\\
r_k=\frac{2(2k-2-\alpha)}{(2k+2+\alpha)^2}\log\frac1{\etainf},\qquad
c_k=\frac1{4k}\Big(1+\frac{2(2k-2-\alpha)^2}{(2k+2+\alpha)^2}\log\frac1{\etainf}\Big).
\end{gathered}
\end{equation}
Under assumption \eqref{eq:range} we have $\frac{2+\alpha}{k}<\etainf<1$, so all of them are positive, and a direct computation gives, with $a_k$ as in \eqref{eq:gp},
\begin{equation}\label{eq:ab}
b_k-a_k=\frac1{2(2+\alpha)}>0,\qquad a_k-r_k=\frac{2}{2k+2+\alpha}\log\frac1{\etainf}>0 .
\end{equation}

We recall the structure of the solutions of \cite{GY}. From now on $C$ denotes a positive constant independent of $p$, possibly changing from line to line, and the parameters $\tau,\eta,\delta,\beta,\rho$ are those of \cite{GY}, depending on $p$. For $\alpha=0$ all the facts below are proved in \cite{BIP}, the ansatz being the same.

\begin{enumerate}[label=\textup{(P\arabic*)},leftmargin=*]
\item\label{P1} \emph{Decomposition} \cite[(2.17), Propositions 5.1 and 5.5]{GY}: $u_p=\Upsilon+\phi$, where
\[
\Upsilon=\tau\Big(PU_1+\frac{PV_1}{p}+\frac{PW_1}{p^2}\Big)-\tau\eta\Big(PU_2+\frac{PV_2}{p}+\frac{PW_2}{p^2}\Big),
\qquad \|\phi\|_{L^\infty(\Omega)}\le\frac C{p^3},
\]
with $\eta=\eta_p\to\etainf$; here
\[
U_1(x)=\log\frac{2(2+\alpha)^2\delta^{2+\alpha}}{(|x|^{2+\alpha}+\delta^{2+\alpha})^2},
\qquad
U_2(x)=\log\frac{8k^2\beta^{2k}}{(|x^k-\rho^k|^2+\beta^{2k})^2},
\]
which solve $-\Delta U_1=|x|^\alpha e^{U_1}$ and $-\Delta U_2=|x|^{2k-2}e^{U_2}$
in $\mathbb R^2$, $x^k$ being understood in complex notation; moreover
here $V_1=V_\alpha(x/\delta)$, $W_1=W_\alpha(x/\delta)$, $V_2=V_0\big((x^k-\rho^k)/\beta^k\big)$, $W_2=W_0\big((x^k-\rho^k)/\beta^k\big)$, where $V_\alpha,W_\alpha,V_0,W_0$ are smooth radial functions with
\begin{equation}\label{eq:VW}
V_\alpha(y)=C_1\log|y|+O(|y|^{-1})\ \text{ as }|y|\to\infty,\qquad
|y|\,|\nabla V_\alpha(y)|\le C\ \text{ for every } y\in\mathbb R^2,
\end{equation}
and the same holds for $W_\alpha$, $V_0$, $W_0$ with constants $C_2,C_3,C_4$, see \cite[(2.7)--(2.10)]{GY}; these correction terms are introduced as in \cite{PR,BIP}.
\item\label{P2} \emph{Parameters} \cite[Lemmas 3.1--3.3]{GY}: $p\tau\to A_k$, \eqref{eq:param} holds, $\frac{2+\alpha}k<\eta<1$ for $p$ large,  $p^{-1}\log \rho\to -r_k$ and $\delta/\rho+\beta/\rho\le Ce^{-\eps p}$ for some $\eps>0$.
\item\label{P3} \emph{Expansions near the peaks} \cite[(3.19), (3.21)]{GY}: for some $\theta\in(0,1)$ and $\eps>0$,
\begin{align}
\Upsilon(\delta y)&=\tau p\Big(1+\frac{U_\alpha(y)}p+\frac{V_\alpha(y)}{p^2}+\frac{W_\alpha(y)}{p^3}+O(e^{-\eps p})\Big),&& |y|\le\delta^{-\theta},\label{eq:near0}\\
\Upsilon\big(\sqrt[k]{\beta^ky+\rho^k}\big)&=-\tau\eta p\Big(1+\frac{U_0(y)}p+\frac{V_0(y)}{p^2}+\frac{W_0(y)}{p^3}+O(e^{-\eps p})\Big),&& |y|\le\beta^{-k\theta},\label{eq:nearpeak}
\end{align}
where $U_\alpha(y)=\log\frac{2(2+\alpha)^2}{(1+|y|^{2+\alpha})^2}$ and $U_0(y)=\log\frac{8}{(1+|y|^2)^2}$.
\item\label{P4} \emph{Error and linearized operator} \cite[Proposition 3.8, Lemma 5.2]{GY}: the error $\mathcal  E=\Delta\Upsilon+|x|^\alpha|\Upsilon|^{p-1}\Upsilon$ satisfies
\[
|\mathcal E(x)|\le\frac C{p^4}\bigg(\frac{|x|^\alpha\delta^{(2+\alpha)\lambda}}{(|x|^{2+\alpha}+\delta^{2+\alpha})^{1+\lambda}}+\frac{\beta^{(2+\alpha)k\lambda}|x|^{2k-2}}{(|x^k-\rho^k|^2+\beta^{2k})^{1+\frac{2+\alpha}2\lambda}}\bigg)
\]
for some $\lambda\in(0,1)$, and, for every $\psi$ with $\|\psi\|_\infty\le C/p^3$,
\[
p|x|^\alpha|\Upsilon+\psi|^{p-2}\le C\big(|x|^\alpha e^{U_1}+|x|^{2k-2}e^{U_2}+(Cp^{-2})^{p-2}\big).
\]
Moreover $\|\Upsilon\|_{L^\infty(\Omega)}\le C$, which follows from \cite[(2.18), Lemmas 3.1 and 3.4]{GY} (see the proof of \cite[Theorem 1.1]{GY}).
\end{enumerate}

We also need a version of \cite[Lemma 3.4]{GY} including derivatives. Fix $r_0>0$ with $B_{2r_0}(0)\subset\Omega$.

\begin{lemma}\label{lem:proj}
For $f\in\{U_1,V_1,W_1,U_2,V_2,W_2\}$ there are constants $c_f=c_f(p)$ such that $\|Pf-f-c_f\|_{L^\infty(\Omega)}\le C$ and $\|\nabla(Pf-f)\|_{L^\infty(B_{r_0})}\le C$. Moreover, uniformly for $x\in\Omega$ with $|x|\ge\delta$ and $|x^k-\rho^k|\ge\beta^k$,
\begin{equation}\label{eq:middle}
\frac{\Upsilon(x)}{\tau}=-\Big(2(2+\alpha)-\frac{C_1}p-\frac{C_2}{p^2}\Big)\log|x|+\eta\Big(4-\frac{C_3}p-\frac{C_4}{p^2}\Big)\log|x^k-\rho^k|+O(1).
\end{equation}
\end{lemma}

\begin{proof}
The function $Pf-f$ is harmonic in $\Omega$ and $Pf-f=-f$ on $\partial\Omega$. On $\partial\Omega$ we have $|x|\ge 2r_0\gg\delta$ and $|x^k-\rho^k|\ge r_0^k\gg\beta^k$, so by the explicit form of $U_1,U_2$ and by \eqref{eq:VW},
\[
\begin{gathered}
U_1=\log\big(2(2+\alpha)^2\delta^{2+\alpha}\big)+O(1),\qquad V_1=-C_1\log\delta+O(1),\\
U_2=\log(8k^2\beta^{2k})+O(1),\qquad V_2=-kC_3\log\beta+O(1)
\end{gathered}
\]
uniformly on $\partial\Omega$, and similarly for $W_1,W_2$. The maximum principle gives the first claim with $c_f$ the opposite of the constant above, and interior gradient estimates for harmonic functions give the second. For \eqref{eq:middle}, \cite[Lemma 3.4]{GY} gives
\[
PU_1=U_\alpha\big(\tfrac x\delta\big)-2(2+\alpha)\log\delta+O(1),\qquad PU_2=U_0\Big(\frac{x^k-\rho^k}{\beta^k}\Big)-4k\log\beta+O(1),
\]
and analogous formulas for $PV_i,PW_i$. Since $|x|/\delta\ge1$ and $|x^k-\rho^k|/\beta^k\ge1$, we have $U_\alpha(x/\delta)=-2(2+\alpha)\log\frac{|x|}\delta+O(1)$, $U_0\big(\frac{x^k-\rho^k}{\beta^k}\big)=-4\log\frac{|x^k-\rho^k|}{\beta^k}+O(1)$, and \eqref{eq:VW} gives the corresponding expansions of $V_\alpha,W_\alpha,V_0,W_0$; the terms in $\log\delta$, $\log\beta$ cancel, and \eqref{eq:middle} follows.
\end{proof}

\section{The nodal set: proof of Theorem \ref{thm:nodal}}\label{sec:nodal}

Throughout this section $p$ is large, and $K\ge8$ is a constant to be fixed in Step 3, independent of $p$. We split $\Omega$ into
\[
D_0:=B_{K\delta}(0),\qquad D:=\{K\delta\le|x|\le\rho/K\},\qquad \Omega':=\Omega\setminus\overline{B_{\rho/K}(0)} .
\]
Recall that $\tau\sim A_k/p$, so that, by \ref{P1}, $|\phi|\le C\tau/p^2$.

\smallskip\noindent\textbf{Step 1: $u_p>0$ in $\overline{D_0}$.} By \eqref{eq:near0}, for $|y|\le K$ we have $\Upsilon(\delta y)=\tau p\big(1+O(1/p)\big)\ge\tau p/2$, hence $u_p\ge\tau p/2-C/p^3>0$ in $\overline{D_0}$.

\smallskip\noindent\textbf{Step 2: $u_p<0$ on $\partial B_{\rho/K}(0)$.} For $|x|=\rho/K$ we have $|x^k-\rho^k|\ge\rho^k/2$ and $\log|x^k-\rho^k|=k\log\rho+O(1)$, $\log|x|=\log\rho+O(1)$. Then \eqref{eq:middle} gives
\[
\frac{\Upsilon(x)}{\tau}=\big(4k\eta-2(2+\alpha)+O(\tfrac1p)\big)\log\rho+O(1).
\]
By \ref{P2},  $k\eta>2+\alpha$, then $4k\eta-2(2+\alpha)\ge c>0$ and $\log\rho\le-\frac{r_k}2\,p$ for $p$ large, so $\Upsilon\le-c'\tau p$ on $\partial B_{\rho/K}$ and $u_p\le-c'\tau p+Cp^{-3}<0$ there.

\smallskip\noindent\textbf{Step 3: $x\cdot\nabla u_p<0$ in $D$.} We first compute $x\cdot\nabla\Upsilon$. By Lemma \ref{lem:proj}, $|x\cdot\nabla(Pf-f)|\le C|x|$ in $D$, and
\[
x\cdot\nabla U_1(x)=-2(2+\alpha)\frac{|x|^{2+\alpha}}{|x|^{2+\alpha}+\delta^{2+\alpha}}\le-2(2+\alpha)\big(1-K^{-(2+\alpha)}\big),\qquad
|x\cdot\nabla V_1|+|x\cdot\nabla W_1|\le C,
\]
the last bound by \eqref{eq:VW}. Next, let $z(x)=(x^k-\rho^k)/\beta^k$, which is holomorphic, so that $|\nabla(F\circ z)|=|\nabla F(z)|\,|z'(x)|=k|x|^{k-1}\beta^{-k}|\nabla F(z)|$. 
For $x\in D$, we have
\[
|x^k-\rho^k|\ge\rho^k-|x|^k\ge(1-K^{-k})\rho^k>0,
\]
so $z(x)\ne0$. Since $U_2=U_0(z)+\log k^2-2k\log\beta$ and $|\nabla U_0(z)|+|\nabla V_0(z)|+|\nabla W_0(z)|\le C|z|^{-1}$, we get in $D$
\[
|x\cdot\nabla U_2|+|x\cdot\nabla V_2|+|x\cdot\nabla W_2|\le C\,\frac{k|x|^k}{|x^k-\rho^k|}  \le\frac{CK^{-k}}{1-K^{-k}}\le CK^{-k}.
\]
Therefore
\begin{align*}
\frac{x\cdot\nabla\Upsilon(x)}{\tau}
={}& x\cdot\left( \nabla PU_1+\frac{\nabla PV_1}{p}
 +\frac{\nabla PW_1}{p^2}\right)- \eta x\cdot\left( \nabla PU_2+\frac{\nabla PV_2}{p}
 +\frac{\nabla PW_2}{p^2}\right)\\
\le {}& x\cdot\left( \nabla U_1+\frac{\nabla V_1}{p}
 +\frac{\nabla W_1}{p^2}\right)+ \eta |x|\left|\left( \nabla U_2+\frac{\nabla V_2}{p}
 +\frac{\nabla W_2}{p^2}\right)\right|+O(|x|)
\\
\le{}&-2{(2+\alpha)}+C( K^{-{(2+\alpha)}}+K^{-k}+p^{-1}+\rho).
\end{align*}
where $C$ is independent of $K\ge8$ and of $p$. Choose first $K\ge8$ such that
\[
C(K^{-{(2+\alpha)}}+K^{-k})\le {(2+\alpha)}/2.
\]
Since $\rho\to0$ by \eqref{eq:param}, choose next $p$ sufficiently large that
\[
C(p^{-1}+\rho)\le {(2+\alpha)}/2.
\]
Consequently, we obtain
\begin{align}\label{fy27}
\begin{aligned}
\tau^{-1}x\cdot\nabla\Upsilon
\le-2{(2+\alpha)}+C(K^{-{(2+\alpha)}}+K^{-k}+p^{-1}+\rho)\le-{(2+\alpha)}
\qquad\text{in }D.
\end{aligned}
\end{align}
Next we estimate $\nabla\phi$. By (2.20) in \cite{GY}, $\phi$ solves $\Delta\phi=-\mathcal E-\mathcal N(\phi)-p|x|^\alpha|\Upsilon|^{p-1}\phi$, where $\mathcal N(\phi)=|x|^\alpha\big(|\Upsilon+\phi|^{p-1}(\Upsilon+\phi)-|\Upsilon|^{p-1}\Upsilon-p|\Upsilon|^{p-1}\phi\big)$, so that $|\mathcal N(\phi)|\le p^2|x|^\alpha|\Upsilon+\psi|^{p-2}\phi^2$ for some $|\psi|\le|\phi|$. Fix $s\in[K\delta,\rho/K]$ and consider the annulus $A'_s=\{s/4\le|x|\le4s\}$, which lies in $\{|x|\ge2\delta\}\cap\{|x^k-\rho^k|\ge\rho^k/2\}$ since $K\ge8$. In $A'_s$, \ref{P4} gives
\[
s^2|\mathcal E|\le\frac C{p^4}\Big(\big(\tfrac\delta s\big)^{(2+\alpha)\lambda}+\big(\tfrac s\rho\big)^{2k}\Big)\le\frac C{p^4},\qquad
s^2\,p|x|^\alpha|\Upsilon+\psi|^{p-2}\le C\Big(\big(\tfrac\delta s\big)^{2+\alpha}+\frac{s^{2k}\beta^{2k}}{\rho^{4k}}+e^{-p}\Big)\le C,
\]
and therefore, using $\|\Upsilon\|_\infty\le C$ and $\|\phi\|_\infty\le C/p^3$, $s^2\|\mathcal E+\mathcal N(\phi)+p|x|^\alpha|\Upsilon|^{p-1}\phi\|_{L^\infty(A'_s)}\le C/p^3$. The function $\phi(sy)$ satisfies 
$\Delta_y (\phi(sy))=s^2(\Delta_x \phi)(sy)$ and so the previous estimates give $|\Delta_y (\phi(sy))|\le C/p^3$
 and $|\phi(sy)|\le C/p^3$ in $\{1/4\le|y|\le4\}$,  and interior elliptic estimates give $|\nabla_y(\phi(sy))|=s|(\nabla\phi)(sy)|\le C/p^3$
on $\{1/2\le|y|\le2\}$; taking $s=|x|$ and $y=x/|x|$ we get
\[
|x|\,|\nabla\phi(x)|\le\frac C{p^3}\qquad\text{in }D .
\]
Since $\tau\ge c/p$, we conclude $x\cdot\nabla u_p\le-(2+\alpha)\tau+C/p^3<0$ in $D$, which is (ii).

\smallskip\noindent\textbf{Step 4: $u_p<0$ in $\Omega'$ and $\partial_\nu u_p>0$ on $\partial\Omega$.} We first show that $u_p\le C/p$ in $\Omega'$. Near the negative peaks, i.e.\ where $|x^k-\rho^k|<\beta^k$, \eqref{eq:nearpeak} gives $\Upsilon<0$. Elsewhere in $\Omega'$, \eqref{eq:middle} holds, and $\log|x^k-\rho^k|\le k\log\big((K+1)|x|\big)$;
moreover, since $|x|\ge\rho/K$ and $|x^k-\rho^k|\ge\beta^k$, \eqref{eq:param} gives
$|\log|x||+|\log|x^k-\rho^k||\le Cp$, so that
\[
\frac{\Upsilon(x)}\tau\le\big(4k\eta-2(2+\alpha)\big)\log|x|+C\le C,
\]
because $4k\eta>2(2+\alpha)$ and $|x|\le\operatorname{diam}\Omega$. Hence $u_p\le C\tau+Cp^{-3}\le C/p$ in $\Omega'$.\\
Now let $w=u_p^+\chi_{\Omega'}$. By Step 2, $u_p<0$ on $\partial B_{\rho/K}$, and $u_p=0$ on $\partial\Omega$, so $w\in H^1_0(\Omega')$. Testing \eqref{eq:H} with $w$,
\[
\int_{\Omega'}|\nabla w|^2=\int_{\Omega'}|x|^\alpha w^{p+1}\le(\operatorname{diam}\Omega)^\alpha\Big(\frac Cp\Big)^{p-1}\int_{\Omega'}w^2\le\frac{(\operatorname{diam}\Omega)^\alpha}{\lambda_1(\Omega)}\Big(\frac Cp\Big)^{p-1}\int_{\Omega'}|\nabla w|^2,
\]
where $\lambda_1(\Omega)$ is the first Dirichlet eigenvalue of $\Omega$. For $p$ large the constant is smaller than $1$, so $w\equiv0$, i.e.\ $u_p\le0$ in $\Omega'$. 
Finally, for $p$ large $\overline{B_{\rho/K}(0)}\subset B_{r_0}(0)$, so that
$\Omega'$ is connected, and $-u_p\ge0$ satisfies $-\Delta(-u_p)=c(x)(-u_p)$ in
$\Omega'$ with $c=|x|^\alpha|u_p|^{p-1}\ge0$ bounded. Since $u_p<0$ on
$\partial B_{\rho/K}$, $-u_p\not\equiv0$ in $\Omega'$, and the strong maximum
principle and the Hopf lemma give $u_p<0$ in $\Omega'$ and $\partial_\nu u_p>0$
on $\partial\Omega$. Together with Step 1 this proves (i).

\smallskip\noindent\textbf{Step 5: the nodal curve.} By Steps 1-4, the zeros of $u_p$ lie in the interior of $D$. For every $\theta$, the function $r\mapsto u_p(re^{i\theta})$ is positive at $r=K\delta$, negative at $r=\rho/K$ and strictly decreasing on $[K\delta,\rho/K]$ by (ii). Hence it has exactly one zero $g_p(\theta)\in(K\delta,\rho/K)$, and $\partial_ru_p(g_p(\theta)e^{i\theta})<0$. By the implicit function theorem $g_p$ is smooth, and by the symmetries of $u_p$ it is even and $\frac{2\pi}k$-periodic. This gives (iii), except \eqref{eq:gp}, and (iv): $\Omega^+=\{r<g_p(\theta)\}$ is star-shaped, and
$\Omega^-=\{r>g_p(\theta)\}\cap\Omega$ is connected, being the union of the
connected sets $\{g_p(\theta)<r<2\rho/K\}$ and $\Omega'$, which intersect.\\
To prove \eqref{eq:gp} we use \cite[(3.22)]{GY}, which gives, for $x\in D$,
\[
\frac{\Upsilon(x)}\tau=p-\Big(2(2+\alpha)+O\big(\tfrac1p\big)\Big)\log\frac{|x|}\delta+4\eta\log\Big|\frac{x^k}{\rho^k}-1\Big|+O(1)=p-2(2+\alpha)\log\frac{|x|}\delta+O(1),
\]
since $\log\frac{|x|}\delta\le Cp$ and $|x|^k\le K^{-k}\rho^k$ in $D$. As $|\phi|/\tau\le C/p^2$, the zero satisfies $\log\frac{g_p(\theta)}\delta=\frac p{2(2+\alpha)}+O(1)$ uniformly in $\theta$, and by \eqref{eq:param}
\[
\log g_p(\theta)=-\Big(b_k-\frac1{2(2+\alpha)}+o(1)\Big)p=-(a_k+o(1))p .
\]
This concludes the proof of Theorem \ref{thm:nodal}. \qed

\section{Necessary conditions: proof of Theorem \ref{thm:necessary}}\label{sec:sharp}

Throughout this section $(u_n)$ is a $k$-cluster.
By \eqref{eq:energy-bound} and the argument of \cite[Proposition 2.7]{GGP13}
(see also \cite[(5.2)]{WWWZ}), which applies since $|x|^\alpha$ is bounded in
$\Omega$, we have $\sup_n\|u_n\|_{L^\infty(\Omega)}<\infty$. Moreover (C3) and
$\rho_n\to0$ give $\varepsilon_n,  \sigma_{j,n} \to 0$ and $p_n\mu_n^{p_n-1}\to\infty$ and
$p_n m_{j,n}^{p_n-1}|\xi_{j,n}|^{2+\alpha}\to\infty$. Hence, up to a subsequence,
$\mu_n\to\mu_\infty\ge1$ and, by (C1), $m_{j,n}\to m_\infty\ge1$ for every
$j=1,\dots,k$; since these limits will be identified in
Theorem~\ref{thm:necessary}, the whole sequence converges.
For $R>0$ we set
\[
A_{n,R}:=B_{R\varepsilon_n}(0)\cup\bigcup_{j=1}^{k}B_{R\sigma_{j,n}}(\xi_{j,n});
\]
by (C3) and \eqref{eq:polygon}, for $n$ large these balls are pairwise disjoint
and contained in any fixed ball $B_r(0)$.
We first compute the contribution of each bubble to the mass and to the energy.
\begin{lemma}\label{lem:masses}
For every $j=1,\dots,k$, as $n\to\infty$ and then $R\to\infty$,
\begin{align*}
&\int_{B_{R\varepsilon_n}(0)}V_n\,dx\to4\pi(2+\alpha), &&
\int_{B_{R\sigma_{j,n}}(\xi_{j,n})}V_n\,dx\to8\pi,\\
&\int_{B_{R\varepsilon_n}(0)}V_nu_n\,dx\to4\pi(2+\alpha)\mu_\infty, &&
\int_{B_{R\sigma_{j,n}}(\xi_{j,n})}V_nu_n\,dx\to-8\pi m_\infty,\\
&\int_{B_{R\varepsilon_n}(0)}V_nu_n^2\,dx\to4\pi(2+\alpha)\mu_\infty^2, &&
\int_{B_{R\sigma_{j,n}}(\xi_{j,n})}V_nu_n^2\,dx\to8\pi m_\infty^2 .
\end{align*}
\end{lemma}
\begin{proof}
Let $z_n^+(y)=\frac{p_n}{\mu_n}\big(u_n(\varepsilon_n y)-\mu_n\big)$. By (C2),
$u_n(\varepsilon_n y)=\mu_n(1+z_n^+/p_n)>0$ on $B_R$ for $n$ large and, since
$p_n\mu_n^{p_n-1}\varepsilon_n^{2+\alpha}=1$, for $q=0,1,2$
\[
\int_{B_{R\varepsilon_n}}V_nu_n^q\,dx
=\mu_n^q\int_{B_R}|y|^\alpha\Big(1+\frac{z_n^+}{p_n}\Big)^{p_n-1+q}dy
\to\mu_\infty^q\int_{B_R}|y|^\alpha e^{U^+}dy,
\]
by uniform convergence on $B_R$. Near $\xi_{j,n}$ we write
$u_n(\xi_{j,n}+\sigma_{j,n}y)=-m_{j,n}(1+z^-_{j,n}/p_n)$; since
$|\xi_{j,n}+\sigma_{j,n}y|^\alpha=|\xi_{j,n}|^\alpha\big(1+O(R\sigma_{j,n}/\rho_n)\big)$
and $p_n m_{j,n}^{p_n-1}|\xi_{j,n}|^\alpha\sigma_{j,n}^2=1$, by (C1)--(C3) we get
in the same way
$\int_{B_{R\sigma_{j,n}}(\xi_{j,n})}V_nu_n^q\,dx\to(-m_\infty)^q\int_{B_R}e^{U^-_j}dy$.
Finally $\int_{\mathbb R^2}|y|^\alpha e^{U^+}=4\pi(2+\alpha)$ by \cite{PT01} and
$\int_{\mathbb R^2}e^{U^-_j}=8\pi$ by \cite{CL91}; letting $R\to\infty$
concludes the proof.
\end{proof}
We denote by $G(x,y)=\frac1{2\pi}\log\frac1{|x-y|}+H(x,y)$ the Green function of
$-\Delta$ in $\Omega$ with Dirichlet boundary conditions and by $H$ its regular
part, so that
\begin{equation}\label{eq:greenf}
p_n u_n(x)=\int_\Omega G(x,y)V_n(y)u_n(y)\,dy .
\end{equation}
Since $0$ is the only concentration point, $p_nu_n$ is bounded on compact
subsets of $\overline\Omega\setminus\{0\}$: indeed, by \eqref{eq:energy-bound}
and H\"older's inequality $\int_\Omega V_n|u_n|\le C$, and the claim follows
from \eqref{eq:greenf}, splitting the integral
into a small ball around $0$ and its complement (see \cite[Lemma 5.1]{WWWZ}).
Hence
$V_n\to0$ and $V_n|u_n|\to0$ uniformly there. In particular, by (C4),
$\int_{B_r(0)}V_n\,dx\to4\pi(2+\alpha)+8\pi k$ for every $r>0$ with
$B_r(0)\subset\Omega$, and Lemma~\ref{lem:masses} gives
$\lim_{R\to\infty}\limsup_{n\to\infty}\int_{B_r(0)\setminus A_{n,R}}V_n\,dx=0$.
Since $|u_n|\le C$, we conclude
\begin{equation}\label{eq:no-mass}
\lim_{R\to\infty}\limsup_{n\to\infty}\int_{\Omega\setminus A_{n,R}}
V_n|u_n|\,dx=0 .
\end{equation}
By definition of $\varepsilon_n$, $\sigma_{j,n}$ and \eqref{eq:polygon},
\begin{equation}\label{4.1}
\frac1{p_n}\log\frac1{\varepsilon_n}\to\frac{\log\mu_\infty}{2+\alpha},\qquad
\frac1{p_n}\log\frac1{\sigma_{j,n}}=\frac{\log m_\infty}{2}
-\frac{\alpha}{2}\,\frac1{p_n}\log\frac1{\rho_n}+o(1)\quad(j=1,\dots,k).
\end{equation}
In what follows, $o_R(1)$ denotes a quantity whose $\limsup_{n\to\infty}$
tends to $0$ as $R\to\infty$. Since $\mu_n$ and $m_{j,n}$ are bounded,
$\log\frac1{\varepsilon_n}+\max_j\log\frac1{\sigma_{j,n}}\le Cp_n$; hence, for
$y\in\Omega\setminus A_{n,R}$,
\begin{equation}\label{4.2}
0<G(0,y)\le\frac1{2\pi}\log\frac1{R\varepsilon_n}+C\le Cp_n,\qquad
0<G(\xi_{1,n},y)\le\frac1{2\pi}\log\frac1{R\sigma_{1,n}}+C\le Cp_n,
\end{equation}
and \eqref{eq:no-mass} gives
$\frac1{p_n}\big|\int_{\Omega\setminus A_{n,R}}G(x,y)V_n(y)u_n(y)\,dy\big|=o_R(1)$
for $x\in\{0,\xi_{1,n}\}$.
\begin{lemma}[Green identities]\label{lem:green}
The limit $\ell:=\lim_n\frac1{p_n}\log\frac1{\rho_n}$ exists, $\ell\in[0,\infty)$,
and
\begin{align}
\mu_\infty&=2\mu_\infty\log\mu_\infty-4k\,m_\infty\ell, \label{4.3}\\
-m_\infty&=2(2+\alpha)\mu_\infty\ell-2m_\infty\log m_\infty+2\alpha m_\infty\ell
-4(k-1)m_\infty\ell. \label{4.4}
\end{align}
\end{lemma}
\begin{proof}
We use the representation formula at $x=0$ and $x=\xi_{1,n}$, and split
$\Omega=A_{n,R}\cup(\Omega\setminus A_{n,R})$.

\emph{At $x=0$.} For $y=\varepsilon_n z\in B_{R\varepsilon_n}(0)$,
$G(0,y)=\frac1{2\pi}\big(\log\frac1{\varepsilon_n}+\log\frac1{|z|}\big)+O(1)$;
since $z\mapsto\log\frac1{|z|}$ is integrable on $B_R$, Lemma~\ref{lem:masses}
gives
\[
\frac1{p_n}\int_{B_{R\varepsilon_n}(0)}G(0,y)V_nu_n\,dy
=\mu_n\big(2(2+\alpha)+o_R(1)+o(1)\big)\frac1{p_n}\log\frac1{\varepsilon_n}
+O\Big(\frac{C_R}{p_n}\Big).
\]
For $y\in B_{R\sigma_{j,n}}(\xi_{j,n})$ we have
$|y|=|\xi_{j,n}|\big(1+O(R\sigma_{j,n}/\rho_n)\big)$, so that, by
\eqref{eq:polygon}, $G(0,y)=\frac1{2\pi}\log\frac1{\rho_n}+O(1)$ and
\[
\frac1{p_n}\int_{B_{R\sigma_{j,n}}(\xi_{j,n})}G(0,y)V_nu_n\,dy
=-m_{j,n}\big(4+o_R(1)+o(1)\big)\frac1{p_n}\log\frac1{\rho_n}
+O\Big(\frac1{p_n}\Big).
\]
Summing up, with \eqref{4.2}, \eqref{4.1} and (C1),
\[
\mu_n=2\mu_n\log\mu_n-4k\,m_{1,n}\big(1+o_R(1)+o(1)\big)
\frac1{p_n}\log\frac1{\rho_n}+o_R(1)+o(1).
\]
This shows that $\frac1{p_n}\log\frac1{\rho_n}$ is bounded, and letting
$n\to\infty$ and then $R\to\infty$ we obtain that it converges and \eqref{4.3}
holds. Clearly $\ell\ge0$.

\emph{At $x=\xi_{1,n}$.} For $y\in B_{R\varepsilon_n}(0)$ we have
$G(\xi_{1,n},y)=\frac1{2\pi}\log\frac1{\rho_n}+O(1)$; for
$y=\xi_{1,n}+\sigma_{1,n}z\in B_{R\sigma_{1,n}}(\xi_{1,n})$,
$G(\xi_{1,n},y)=\frac1{2\pi}\big(\log\frac1{\sigma_{1,n}}+\log\frac1{|z|}\big)+O(1)$;
for $y\in B_{R\sigma_{j,n}}(\xi_{j,n})$, $j\neq1$, by \eqref{eq:polygon},
$G(\xi_{1,n},y)=\frac1{2\pi}\log\frac1{\rho_n}+O(1)$. As before,
Lemma~\ref{lem:masses} and \eqref{4.2} give
\[
-m_{1,n}=2(2+\alpha)\mu_n\frac1{p_n}\log\frac1{\rho_n}
-4m_{1,n}\frac1{p_n}\log\frac1{\sigma_{1,n}}
-4\sum_{j\neq1}m_{j,n}\frac1{p_n}\log\frac1{\rho_n}+o_R(1)+o(1),
\]
and \eqref{4.4} follows from \eqref{4.1} and (C1).
\end{proof}
\begin{lemma}[Pohozaev identity]\label{lem:pohozaev}
$m_\infty(2k-2-\alpha)=2(2+\alpha)\mu_\infty$. In particular $2k>2+\alpha$ and
$m_\infty/\mu_\infty=\eta_{\infty,k}$.
\end{lemma}
\begin{proof}
Let $M:=4\pi(2+\alpha)\mu_\infty-8\pi k\,m_\infty$. By Lemma~\ref{lem:masses},
\eqref{eq:no-mass} and since $V_n|u_n|\to0$ uniformly on compact subsets of
$\overline\Omega\setminus\{0\}$, the measures $V_nu_n\,dx$ converge weakly to
$M\delta_0$. From the representation formula we deduce in a standard way that
\begin{equation}\label{4.5}
p_nu_n\to M\,G(\cdot,0)\quad\text{in } C^1_{\rm loc}(\Omega\setminus\{0\}).
\end{equation}
Fix $r\in(0,r_0)$. Multiplying \eqref{eq:H} by $x\cdot\nabla u_n$ and integrating
on $B_r=B_r(0)$ we obtain the Pohozaev identity
\[
\frac{2+\alpha}{p_n+1}\int_{B_r}|x|^\alpha|u_n|^{p_n+1}
=\int_{\partial B_r}r\Big((\partial_\nu u_n)^2-\frac12|\nabla u_n|^2\Big)d\sigma
+\frac{r^{1+\alpha}}{p_n+1}\int_{\partial B_r}|u_n|^{p_n+1}d\sigma .
\]
We multiply by $p_n^2$ and let $n\to\infty$. The left-hand side equals
$\frac{(2+\alpha)p_n}{p_n+1}\int_{B_r}V_nu_n^2$; since $A_{n,R}\subset B_r$ for
$n$ large, by Lemma~\ref{lem:masses}, \eqref{eq:no-mass} and $|u_n|\le C$, it
tends to $(2+\alpha)\big(4\pi(2+\alpha)\mu_\infty^2+8\pi k\,m_\infty^2\big)$. The
last term tends to $0$, since $V_n|u_n|\to0$ uniformly on $\partial B_r$. By
\eqref{4.5},
$p_n\nabla u_n\to M\big(-\frac{x}{2\pi|x|^2}+\nabla_xH(x,0)\big)$ uniformly on
$\partial B_r$, so the first term on the right tends to
$\frac{M^2}{4\pi}+O(r)$. Letting $r\to0$,
\[
(2+\alpha)\big(4\pi(2+\alpha)\mu_\infty^2+8\pi k\,m_\infty^2\big)
=\frac{M^2}{4\pi}=4\pi\big((2+\alpha)\mu_\infty-2k\,m_\infty\big)^2 .
\]
Expanding, this is
$2(2+\alpha)k\,m_\infty^2=4k^2m_\infty^2-4(2+\alpha)k\,\mu_\infty m_\infty$, that is
$m_\infty(2k-2-\alpha)=2(2+\alpha)\mu_\infty$. Since $\mu_\infty,m_\infty>0$,
necessarily $2k-2-\alpha>0$.
\end{proof}

\begin{proof}[Proof of Theorem~\ref{thm:necessary}]
By Lemma~\ref{lem:pohozaev}, $m_\infty=\eta_{\infty,k}\mu_\infty$. Dividing
\eqref{4.3} by $\mu_\infty$ and \eqref{4.4} by $m_\infty$ we get
\[
2\log\mu_\infty-1=4k\eta_{\infty,k}\,\ell,\qquad
2\log m_\infty-1=2\ell\Big(\frac{2+\alpha}{\eta_{\infty,k}}+2+\alpha-2k\Big).
\]
Subtracting, and using $\log m_\infty-\log\mu_\infty=\log\eta_{\infty,k}$,
\begin{equation}\label{4.6}
\log\eta_{\infty,k}
=\ell\Big(\frac{2+\alpha}{\eta_{\infty,k}}+2+\alpha-2k-2k\eta_{\infty,k}\Big)
=-\ell\,\frac{(1+\eta_{\infty,k})(2k\eta_{\infty,k}-2-\alpha)}{\eta_{\infty,k}} .
\end{equation}
By definition of $\eta_{\infty,k}$ we have
$2k\eta_{\infty,k}-2-\alpha=\frac{(2+\alpha)(2k+2+\alpha)}{2k-2-\alpha}>0$.
Since $\ell\ge0$, \eqref{4.6} gives $\log\eta_{\infty,k}\le0$, that is
\[
2(2+\alpha)\le2k-2-\alpha\iff k\ge\frac{3(2+\alpha)}{2}.
\]
Moreover
$\frac{(1+\eta_{\infty,k})(2k\eta_{\infty,k}-2-\alpha)}{\eta_{\infty,k}}
=\frac{(2k+2+\alpha)^2}{2(2k-2-\alpha)}$, so that \eqref{4.6} gives $\ell=r_k$,
and then
$\log\mu_\infty=\frac12+2k\eta_{\infty,k}r_k=\log A_k$ and
$m_\infty=\eta_{\infty,k}A_k$. If $k=\frac{3(2+\alpha)}{2}$, then
$\eta_{\infty,k}=1$, $\ell=0$ and $\mu_\infty=m_\infty=\sqrt e$.

It remains to prove the upper bound. By (C3), $\sigma_{1,n}=o(\rho_n)$, hence
$\liminf_n\frac1{p_n}\log\frac1{\sigma_{1,n}}\ge\ell$, which by \eqref{4.1}
reads $\log m_\infty\ge(2+\alpha)\ell$. Since
$\log m_\infty=\log\mu_\infty+\log\eta_{\infty,k}
=\frac12+2k\eta_{\infty,k}\ell+\log\eta_{\infty,k}$, this is
\[
0\le\frac12+\ell\,(2k\eta_{\infty,k}-2-\alpha)+\log\eta_{\infty,k}
=\frac12+\frac{\log\eta_{\infty,k}}{1+\eta_{\infty,k}},
\]
where we used \eqref{4.6}. By definition of $\eta_{\infty,k}$, this inequality
reads
\[
\frac12+\frac{2k-2-\alpha}{2k+2+\alpha}\log\frac{2(2+\alpha)}{2k-2-\alpha}\ge0 .
\]
For $k\ge\frac{3(2+\alpha)}{2}$ the logarithm is nonpositive and strictly
decreasing in $k$, while the factor in front of it is positive and increasing;
hence the left-hand side is strictly decreasing in $k$. Since it vanishes at
$k=k_0$ by \cite[(1.6)]{GY}, we conclude $k\le k_0$.

Since these limits do not depend on the subsequence, the whole sequence
converges.
\end{proof}
\begin{proof}[Proof of Corollary~\ref{cor:sharp}]
Existence for $\frac{3(2+\alpha)}2<k<k_0$ is \cite[Theorem 1.1]{GY} for
$\alpha>0$ and \cite{BIP} for $\alpha=0$, and these solutions are $k$-clusters,
as observed after Definition~\ref{def:cluster}. Nonexistence for
$k<\frac{3(2+\alpha)}2$ or $k>k_0$ follows from Theorem~\ref{thm:necessary}.
\end{proof}

\subsection*{Declaration on the use of AI tools}
AI tools were used to assist with the
organization and wording of the manuscript and notation checks. The authors are responsible for the mathematical content
and references.

\subsection*{Acknowledgments}
F.~Gladiali is a member of the Gruppo Nazionale per l'Analisi Matematica, la Probabilit\`a e le loro Applicazioni (GNAMPA) of the Istituto Nazionale di Alta Matematica (INdAM), and was partially supported by INdAM-GNAMPA,  CUP E53C25002010001.


\begin{thebibliography}{99}

\bibitem{AdG} Adimurthi and M. Grossi, \emph{Asymptotic estimates for a
two-dimensional problem with polynomial nonlinearity}, Proc. Amer. Math. Soc.
\textbf{132} (2004), 1013--1019.

\bibitem{AG} A.~L.~Amadori and F.~Gladiali, \emph{The H\'enon problem with large exponent in the disc}, J. Differential Equations \textbf{268} (2020), no.~10, 5892--5944.

\bibitem{BIP} L.~Battaglia, I.~Ianni and A.~Pistoia, \emph{New solutions for the Lane--Emden problem in planar domains}, J. Funct. Anal. \textbf{289} (2025), no.~7, Paper No. 110967.

\bibitem{CL91} W. X. Chen and C. Li, \emph{Classification of solutions of some
nonlinear elliptic equations}, Duke Math. J. \textbf{63} (1991), 615--622.

\bibitem{DIP} F. De Marchis, I. Ianni and F. Pacella, \emph{Asymptotic
analysis and sign-changing bubble towers for Lane--Emden problems}, J. Eur.
Math. Soc. \textbf{17} (2015), 2037--2068.

\bibitem{EPW} P. Esposito, A. Pistoia and J. Wei, \emph{Concentrating
solutions for the H\'enon equation in $\mathbb R^2$}, J. Anal. Math.
\textbf{100} (2006), 249--280.

\bibitem{GI} F.~Gladiali and I.~Ianni, \emph{Quasi-radial solutions for the Lane--Emden problem in the ball}, NoDEA Nonlinear Differential Equations Appl. \textbf{27} (2020), no.~2, Art. 13.

\bibitem{GS} F.~Gladiali and G.~Stegel, \emph{A note on nonradial nodal solutions to the H\'enon problem in the disc}, Indiana Univ. Math. J. \textbf{71} (2022), no.~2, 715--733.

\bibitem{GY} F.~Gladiali and P.~Yang, \emph{New sign-changing solutions to the H\'enon problem in dimension 2}, Calc. Var. Partial Differential Equations (2026), https://doi.org/10.1007/s00526-026-03469-0

\bibitem{GGP13} M. Grossi, C. Grumiau and F. Pacella, \emph{Lane--Emden
problems: asymptotic behavior of low energy nodal solutions}, Ann. Inst.
H. Poincar\'e C Anal. Non Lin\'eaire \textbf{30} (2013), no.~1, 121--140.

\bibitem{GGP14} M.~Grossi, C.~Grumiau and F.~Pacella, \emph{Lane Emden problems with large exponents and singular Liouville equations}, J. Math. Pures Appl. \textbf{101} (2014), no.~6, 735--754.

\bibitem{H} M. H\'enon, \emph{Numerical experiments on the stability of
spherical stellar systems}, Astron. Astrophys. \textbf{24} (1973), 229--238.

\bibitem{PR} A.~Pistoia and T.~Ricciardi, \emph{New sign-changing solutions for the 2D Lane--Emden problem with large exponents}, Discrete Contin. Dyn. Syst. \textbf{44} (2024), no.~10, 2849--2913.

\bibitem{PT01} J. Prajapat and G. Tarantello, \emph{On a class of elliptic
problems in $\mathbb R^2$: symmetry and uniqueness results},
Proc. Roy. Soc. Edinburgh Sect. A \textbf{131} (2001), 967--985.

\bibitem{RW} X. Ren and J. Wei, \emph{On a two-dimensional elliptic problem
with large exponent in nonlinearity}, Trans. Amer. Math. Soc. \textbf{343}
(1994), 749--763.

\bibitem{WWWZ} K. Wang, J. Wei, K. Wu and H. Zhao,
\emph{On bubble tree convergence in the two-dimensional Lane--Emden problem},
preprint (2026), arXiv:2612.16443v1.

\bibitem{ZY} Y. B. Zhang and H. T. Yang, \emph{Multi-peak nodal solutions for a
two-dimensional elliptic problem with large exponent in weighted
nonlinearity}, Acta Math. Appl. Sin. Engl. Ser. \textbf{31} (2015), 261--276.

\end{thebibliography}
\end{document}